\documentclass{conm-p-l}
\usepackage{amssymb}

\usepackage{amsfonts}
\usepackage{eucal}
\usepackage{upgreek}
\begin{document}

\font\eightrm=cmr8
\font\eightit=cmti8
\font\eighttt=cmtt8
\font\tensans=cmss10
\def\emp{\text{\tensans\O}}
\def\tci
{\hbox{\hskip1.8pt$\rightarrow$\hskip-11.5pt$^{^{C^\infty}}$\hskip-1.3pt}}
\def\nft
{\hbox{$n$\hskip3pt$\equiv$\hskip4pt$5$\hskip4.4pt$($mod\hskip2pt$3)$}}
\def\bbR{\mathrm{I\!R}}
\def\rto{\bbR\hskip-.5pt^2}
\def\rtr{\bbR\hskip-.7pt^3}
\def\rfo{\bbR\hskip-.7pt^4}
\def\rn{\bbR^{\hskip-.6ptn}}
\def\mr{\bbR^{\hskip-.6ptm}}
\def\bbZ{\mathsf{Z\hskip-4ptZ}}
\def\bbRP{\text{\bf R}\text{\rm P}}
\def\bbC{{\mathchoice {\setbox0=\hbox{$\displaystyle\rm C$}\hbox{\hbox
to0pt{\kern0.4\wd0\vrule height0.9\ht0\hss}\box0}}
{\setbox0=\hbox{$\textstyle\rm C$}\hbox{\hbox
to0pt{\kern0.4\wd0\vrule height0.9\ht0\hss}\box0}}
{\setbox0=\hbox{$\scriptstyle\rm C$}\hbox{\hbox
to0pt{\kern0.4\wd0\vrule height0.9\ht0\hss}\box0}}
{\setbox0=\hbox{$\scriptscriptstyle\rm C$}\hbox{\hbox
to0pt{\kern0.4\wd0\vrule height0.9\ht0\hss}\box0}}}}
\def\bbQ{{\mathchoice {\setbox0=\hbox{$\displaystyle\rm Q$}\hbox{\raise
0.15\ht0\hbox to0pt{\kern0.4\wd0\vrule height0.8\ht0\hss}\box0}}
{\setbox0=\hbox{$\textstyle\rm Q$}\hbox{\raise
0.15\ht0\hbox to0pt{\kern0.4\wd0\vrule height0.8\ht0\hss}\box0}}
{\setbox0=\hbox{$\scriptstyle\rm Q$}\hbox{\raise
0.15\ht0\hbox to0pt{\kern0.4\wd0\vrule height0.7\ht0\hss}\box0}}
{\setbox0=\hbox{$\scriptscriptstyle\rm Q$}\hbox{\raise
0.15\ht0\hbox to0pt{\kern0.4\wd0\vrule height0.7\ht0\hss}\box0}}}}
\def\bbQ{{\mathchoice {\setbox0=\hbox{$\displaystyle\rm Q$}\hbox{\raise
0.15\ht0\hbox to0pt{\kern0.4\wd0\vrule height0.8\ht0\hss}\box0}}
{\setbox0=\hbox{$\textstyle\rm Q$}\hbox{\raise
0.15\ht0\hbox to0pt{\kern0.4\wd0\vrule height0.8\ht0\hss}\box0}}
{\setbox0=\hbox{$\scriptstyle\rm Q$}\hbox{\raise
0.15\ht0\hbox to0pt{\kern0.4\wd0\vrule height0.7\ht0\hss}\box0}}
{\setbox0=\hbox{$\scriptscriptstyle\rm Q$}\hbox{\raise
0.15\ht0\hbox to0pt{\kern0.4\wd0\vrule height0.7\ht0\hss}\box0}}}}
\def\dimr{\dim_{\hskip.4pt\bbR\hskip-1.2pt}\w}
\def\dimc{\dim_{\hskip.4pt\bbC\hskip-1.2pt}\w}
\def\aff{\mathrm{A\hn f\hh f}\hs}
\def\cx{C\hskip-2pt_x\w}
\def\cy{C\hskip-2pt_y\w}
\def\cz{C\hskip-2pt_z\w}
\def\uy{U\hskip-2.2pt_y\w}
\def\uz{U\hskip-2.2pt_z\w}
\def\upz{U'_{\hskip-1ptz}}
\def\hyp{\hskip.5pt\vbox
{\hbox{\vrule width3ptheight0.5ptdepth0pt}\vskip2.2pt}\hskip.5pt}
\def\ns{\nabla\hskip-2.7pt_}
\def\er{r}
\def\es{s}
\def\hz{\mathcal{H}}
\def\vz{\mathcal{V}}
\def\nrm{^{\mathrm{nrm}}}
\def\df{d\hskip-.8ptf}
\def\dz{\mathcal{D}}
\def\dzp{\dz^\perp}
\def\fv{\mathcal{F}}
\def\gr{\mathcal{G}}
\def\fvp{\fv_{\nrmh p}}
\def\wv{\mathcal{W}}
\def\vt{\mathcal{P}}
\def\tv{\mathcal{T}}
\def\vr{\mathcal{V}}
\def\xs{J}
\def\xl{S}
\def\cs{\mathcal{B}}
\def\zy{\mathcal{Z}}
\def\vtx{\vt_{\nh x}}
\def\fh{f}
\def\g{\mathtt{g}}
\def\rc{\theta}
\def\jm{\mathcal{I}}
\def\ke{\mathcal{K}}
\def\xc{\mathcal{X}_c}
\def\lz{\mathcal{L}}
\def\dla{\mathcal{D}_{\hskip-2ptL}^*}
\def\Lie{\pounds}
\def\lv{\Lie\hskip-1.2pt_v\w}
\def\lo{\lz_0}
\def\xe{\mathcal{E}}
\def\eo{\xe_0}
\def\lsq{\mathsf{[}}
\def\rsq{\mathsf{]}}
\def\hga{\hskip2.3pt\widehat{\hskip-2.3pt\gamma\hskip-2pt}\hskip2pt}
\def\hm{\hskip1.9pt\widehat{\hskip-1.9ptM\hskip-.2pt}\hskip.2pt}
\def\hg{\hskip.9pt\widehat{\hskip-.9pt\g\hskip-.9pt}\hskip.9pt}
\def\hna{\hskip.2pt\widehat{\hskip-.2pt\nabla\hskip-1.6pt}\hskip1.6pt}
\def\hdz{\hskip.9pt\widehat{\hskip-.9pt\dz\hskip-.9pt}\hskip.9pt}
\def\hdp{\hskip.9pt\widehat{\hskip-.9pt\dz\hskip-.9pt}\hskip.9pt^\perp}
\def\hmt{\hskip1.9pt\widehat{\hskip-1.9ptM\hskip-.5pt}_t}
\def\hmz{\hskip1.9pt\widehat{\hskip-1.9ptM\hskip-.5pt}_0}
\def\hmp{\hskip1.9pt\widehat{\hskip-1.9ptM\hskip-.5pt}_p}
\def\hk{\hskip1.5pt\widehat{\hskip-1.5ptK\hskip-.5pt}\hskip.5pt}
\def\hq{\hskip1.5pt\widehat{\hskip-1.5ptQ\hskip-.5pt}\hskip.5pt}
\def\txm{{T\hskip-2.9pt_x\w\hn M}}
\def\tyl{{T\hskip-2.9pt_y\w\hn L}}
\def\tym{{T\hskip-2.9pt_y\w\hn M}}
\def\tyhm{{T\hskip-3.5pt_y\w\hm}}
\def\q{q}
\def\bq{\hat q}
\def\p{p}
\def\w{^{\phantom i}}
\def\x{u}
\def\y{v}
\def\vp{{\tau\hskip-4.55pt\iota\hskip.6pt}}
\def\evp{{\tau\hskip-3.55pt\iota\hskip.6pt}}
\def\vd{\vt\hh'}
\def\vdx{\vd{}\hskip-4.5pt_x}
\def\bz{b\hh}
\def\fe{F}
\def\fy{\phi}
\def\vl{\Lambda}
\def\hy{\mathcal{V}}
\def\vh{h}
\def\bc{C}
\def\mv{V}
\def\vo{V_{\nnh0}}
\def\ao{A_0}
\def\bo{B_0}
\def\uv{\mathcal{U}}
\def\sv{\mathcal{S}}
\def\svp{\sv_p}
\def\xv{\mathcal{X}}
\def\xvp{\xv_p}
\def\yv{\mathcal{Y}}
\def\yvp{\yv_p}
\def\zv{\mathcal{Z}}
\def\zvp{\zv_p}
\def\cv{\mathcal{C}}
\def\dy{\mathcal{D}}
\def\nv{\mathcal{N}}
\def\iv{\mathcal{I}}
\def\gkp{\Sigma}
\def\ret{\sigma}
\def\taw{\uptau}
\def\hs{\hskip.7pt}
\def\hh{\hskip.4pt}
\def\hn{\hskip-.4pt}
\def\nh{\hskip-.7pt}
\def\nnh{\hskip-1pt}
\def\hrz{^{\hskip.5pt\text{\rm hrz}}}
\def\vrt{^{\hskip.2pt\text{\rm vrt}}}
\def\vt{\varTheta}
\def\mtr{\Theta}
\def\op{\varTheta}
\def\vg{\varGamma}
\def\my{\mu}
\def\ny{\nu}
\def\gy{\lambda}
\def\lp{\lambda}
\def\ax{\alpha}
\def\lf{\widetilde{\lp}}
\def\bx{\beta}
\def\ay{a}
\def\by{b}
\def\cy{{y}}
\def\gp{\mathrm{G}}
\def\hp{\mathrm{H}}
\def\kp{\mathrm{K}}
\def\gm{\gamma}
\def\Gm{\Gamma}
\def\Lm{\Lambda}
\def\Dt{\Delta}
\def\dg{\Delta}
\def\sj{\sigma}
\def\lg{\langle}
\def\rg{\rangle}
\def\lr{\langle\hh\cdot\hs,\hn\cdot\hh\rangle}
\def\vs{vector space}
\def\rvs{real vector space}
\def\vf{vector field}
\def\tf{tensor field}
\def\tvn{the vertical distribution}
\def\dn{distribution}
\def\pt{point}
\def\tc{tor\-sion-free connection}
\def\ea{equi\-af\-fine}
\def\rt{Ric\-ci tensor}
\def\pde{partial differential equation}
\def\pf{projectively flat}
\def\pfs{projectively flat surface}
\def\pfc{projectively flat connection}
\def\pftc{projectively flat tor\-sion-free connection}
\def\su{surface}
\def\sco{simply connected}
\def\psr{pseu\-\hbox{do\hs-}Riem\-ann\-i\-an}
\def\inv{-in\-var\-i\-ant}
\def\trinv{trans\-la\-tion\inv}
\def\feo{dif\-feo\-mor\-phism}
\def\feic{dif\-feo\-mor\-phic}
\def\feicly{dif\-feo\-mor\-phi\-cal\-ly}
\def\Feicly{Dif-feo\-mor\-phi\-cal\-ly}
\def\diml{-di\-men\-sion\-al}
\def\prl{-par\-al\-lel}
\def\skc{skew-sym\-met\-ric}
\def\sky{skew-sym\-me\-try}
\def\Sky{Skew-sym\-me\-try}
\def\dbly{-dif\-fer\-en\-ti\-a\-bly}
\def\cf{con\-for\-mal\-ly flat}
\def\ls{locally symmetric}
\def\ecs{essentially con\-for\-mal\-ly symmetric}
\def\rr{Ric\-ci-re\-cur\-rent}
\def\kf{Kil\=ling field}
\def\om{\omega}
\def\vol{\varOmega}
\def\og{\varOmega\hs}
\def\dv{\delta}
\def\ve{\varepsilon}
\def\zt{\zeta}
\def\kx{\kappa}
\def\mf{manifold}
\def\mfd{-man\-i\-fold}
\def\bmf{base manifold}
\def\bd{bundle}
\def\tbd{tangent bundle}
\def\ctb{cotangent bundle}
\def\bp{bundle projection}
\def\prc{pseu\-\hbox{do\hs-}Riem\-ann\-i\-an metric}
\def\prd{pseu\-\hbox{do\hs-}Riem\-ann\-i\-an manifold}
\def\Prd{pseu\-\hbox{do\hs-}Riem\-ann\-i\-an manifold}
\def\npd{null parallel distribution}
\def\pj{-pro\-ject\-a\-ble}
\def\pd{-pro\-ject\-ed}
\def\lcc{Le\-vi-Ci\-vi\-ta connection}
\def\vb{vector bundle}
\def\vbm{vec\-tor-bun\-dle morphism}
\def\kerd{\text{\rm Ker}\hskip2.7ptd}
\def\ro{\rho}
\def\sy{\sigma}
\def\ts{total space}
\def\pmb{\pi}
\def\pl{\partial}
\def\cro{\overline{\hskip-2pt\pl}}
\def\ddb{\pl\hskip1.7pt\cro}
\def\dbd{\cro\hskip-.3pt\pl}
\def\od{Ol\-szak distribution}
\def\qt{\mathcal{E}}
\def\dzxp{\dz\hskip-.3pt_x{}\hskip-4.2pt^\perp}
\def\dzxa{\dz\hskip-.3pt_x{}\hskip-4.2pt^*}
\def\kw{\text{\rm Ker}\hskip2ptW}
\def\gm{\gamma}
\def\rd{d}
\def\mpdp{\hbox{$-$\hskip1pt$+$\hskip1pt$\dots$\hskip1pt$+$}}
\def\dxa{\mathcal{D}_{\hskip-1.3ptx}^*}
\def\hy{\mathcal{V}}
\def\bs{\varSigma}
\def\im{\varPhi}
\def\tb{T\hskip-.3pt\bs}
\def\ri{{\rho}}
\def\sy{symmetric}
\def\tcb{{T_{\hskip-.6pt\cy}\bs}}
\def\tab{{T\hskip.2pt^*\hskip-2.3pt\bs}}

\newtheorem{theorem}{\bf Theorem}[section] 
\newtheorem{proposition}[theorem]{\bf Proposition} 
\newtheorem{lemma}[theorem]{\bf Lemma} 
\newtheorem{corollary}[theorem]{\bf Corollary} 
  
\theoremstyle{definition} 
  
\newtheorem{defn}[theorem]{Definition} 
\newtheorem{notation}[theorem]{Notation} 
\newtheorem{example}[theorem]{Example} 
\newtheorem{conj}[theorem]{Conjecture} 
\newtheorem{prob}[theorem]{Problem} 
  
\theoremstyle{remark} 
  
\newtheorem{remark}[theorem]{\bf Remark}

\title[Pro\-ject\-a\-ble connections]{Pro\-ject\-a\-ble connections}
\author[A. Derdzinski]{Andrzej Derdzinski} 
\address{Department of Mathematics, The Ohio State University, 
Columbus, OH 43210, USA} 
\email{andrzej@math.ohio-state.edu} 
\subjclass[2020]{Primary 53B05; Secondary 53C12}
\keywords{pro\-ject\-a\-ble connections, compact leaves of foliations}
\def\leftmark{A.\ Derdzinski}
\def\rightmark{Pro\-ject\-a\-ble connections}

\begin{abstract}
We study tor\-sion-free connections $\nabla\hskip-1pt$
on manifolds $M\hskip-1pt$ that are pro\-ject\-a\-ble, in a natural sense,
along in\-te\-gra\-ble distributions $\,\vz\hskip-.5pt$.
In addition to providing a
characterization of pro\-ject\-a\-bil\-i\-ty in terms of the curvature tensor,
and describing numerous examples, 
we show that, for the horizontal distribution $\hz\hskip-.5pt$ of the
(necessarily flat) normal connection of a leaf $L\,$ of
$\vz\hskip-1pt$, any normal exponential mapping of $\,L\hskip1pt$ then
sends $\,\hz\hskip1pt$ to $\,\vz\hskip-1pt$. In the case of
co\-di\-men\-sion one and compact leaves, this results in a dichotomy: the 
other nearby leaves then are either all compact, or all noncompact, 
\end{abstract}

\maketitle

\setcounter{section}{0}
\setcounter{theorem}{0}
\renewcommand{\thetheorem}{\Alph{theorem}}
\setcounter{equation}{0}
\section{Introduction}
\setcounter{equation}{0}
Pro\-ject\-a\-bil\-i\-ty of connections along in\-te\-gra\-ble distributions
has been studied by several authors; see, for instance,
\cite{derdzinski-masood} and the references therein.

To be specific, 
we call a tor\-sion-free connection $\,\nabla\hs$ on a manifold {\it
pro\-ject\-a\-ble\/} along an integrable distribution $\,\vz\hs$ (or,
briefly, $\,\vz${\it-pro\-ject\-a\-ble\/}) if
$\,\vz\nh$-pro\-ject\-a\-bil\-i\-ty of local vector fields $\,v,w\,$
(defined in an obvious way -- see Section~\ref{pr}) always implies that
$\,\ns v\w w\,$ is $\,\vz\nh$-pro\-ject\-a\-ble.

We note that pro\-ject\-a\-bil\-i\-ty is equivalently 
characterized by the curvature condition (\ref{crc}), and provide, in 
Sections~\ref{ep}--\ref{ea}, various examples of pro\-ject\-a\-ble
connections.

The main result of this paper, Theorem~\ref{maith}, states that,
given a $\,\vz\nh$-pro\-ject\-a\-ble tor\-sion-free connection on a
manifold $\,M\,$ and a leaf $\,L\,$ of $\,\vz\hs$ with the normal bundle 
realized as a vector sub\-bun\-dle 
of $\,T\nh M\hs$
restricted to $\,L$, and carrying the horizontal distribution $\,\hz\hs$ of
the (necessarily flat) normal connection $\,\nabla\nrm\nnh$,
the resulting normal exponential mapping sends $\,\hz\,$ to $\,\vz\nh$.

Consequently, due to well-known universal description of flat linear
connections, the structure of such $\,\vz\hs$  restricted to a tubular
neighborhood of a {\it compact\/} leaf $\,L$ is very transparent,
being completely determined by a homo\-mor\-phism from the fundamental
group of $\,L\,$ to $\,\mathrm{GL}(d,\bbR)\,$ (namely,
the holo\-nomy representation 
of $\,\nabla\nrm$), with $\,d\,$ denoting here
the co\-di\-men\-sion of $\,\vz\nh$.

For $\,d=1\,$ it then follows rather
easily that the other nearby leaves are either all 
compact, or all noncompact (Proposition~\ref{trodc}).

\renewcommand{\thetheorem}{\thesection.\arabic{theorem}}
\renewcommand{\theequation}{\arabic{section}.\arabic{equation}}
\section{Pro\-ject\-a\-bil\-i\-ty of vector fields and connections}\label{pr}
\setcounter{equation}{0}
All manifolds (by definition, connected), mappings, and 
tensor fields, are assumed to be smooth.

We say that a vector field $\,w\,$ on a manifold $\,M\,$
$\,\pi${\it-pro\-ject\-a\-ble}, for a mapping $\,\pi:M\nh\to\varSigma\,$
between manifolds, if 
$\,d\pi\nnh_x\w w_x\w=u_{\pi(x)}\w$ for some vector field $\,u$ on 
$\,\varSigma\,$ and all $\,x\in M\nh$. 
In the case of an in\-te\-gra\-ble distribution $\,\vz\hs$
on a manifold $\,M\nh$, 
every point of $\,M\,$ has a neighborhood $\,\,U\,$ such that
\begin{equation}\label{fbr}
\begin{array}{l}
\vz\,\mathrm{\ restricted\ to\ }\,\,U\hs\mathrm{\ is\ the\ vertical\ 
distribution\ of\ a}\\
\mathrm{bundle\nh\ projection\nh\ 
}\,\pi\hskip-3pt:\nh U\nh\to\nh\varSigma\,\mathrm{\nh\ with\nh\ 
connected\nh\ fibres.}
\end{array}
\end{equation}
By $\,\vz\nh${\it-pro\-ject\-a\-bil\-i\-ty\/}
of a vector field $\,w\,$ defined
on an open set $\,\,U'\subseteq M\,$ we then mean
its $\,\pi$-pro\-ject\-a\-bil\-i\-ty for any such $\,\pi,\hs U\nh,\varSigma$ 
with $\,\,U\subseteq U'\nh$. 
It is well known -- see, e.g., \cite[formula\ (1.3)]{derdzinski-masood} --
that
\begin{equation}\label{prj}
\begin{array}{l}
w\,\mathrm{\ is\ }\,\vz\nh\hyp\mathrm{pro\-ject\-a\-ble\ if\ and\ 
only\ if,\ for\ every\ local\ section}\\
v\,\mathrm{\ of\ }\vz\nnh\mathrm{\,\ the\ Lie\ 
bracket\ }\,[v,\nh w]\,\mathrm{\ is\ also\ a\ local\ section\ of\
}\hs\vz\nh,
\end{array}
\end{equation}
or, equivalently, the local flow of $\,w\,$ leaves $\,\vz\hs$
invariant.

For a distribution $\,\vz\hs$ parallel relative to 
a tor\-sion-free connection $\,\nabla\hs$ on $\,M\nh$, and $\,w,\,U'$ as
above, (\ref{prj}) with $\,[v,\nh w]=\ns v\w w-\ns w\w v\,$ becomes
\begin{equation}\label{equ}
\begin{array}{l}
w\,\mathrm{\hn\ is\hn\ }\hh\vz\nh\hyp\mathrm{pro\-ject\-a\-ble\hn\
if\hn\ and\hn\ only\hn\ if,\nnh\hn\ whenever\hn\ }\,v\,\mathrm{\hn\ is\hn\
a\hn\ local}\\
\mathrm{section\hh\ of\hh\ }\hs\vz\nnh\mathrm{,\nnh\
so\hh\ must\hh\ be\hh\ the\hh\ covariant\hh\ derivative\hh\ }\,\ns v\w w.
\end{array}
\end{equation}
Given a sub\-man\-i\-fold $\,L\,$ of a manifold $\,M\nh$, by the {\it normal
bundle\/} of $\,L\,$ in $\,M$ we mean, as usual, the quotient 
$\,N\nh L=T\hskip-3pt_L\w\hskip-1.8pt M\nh/T\hn L\,$ of 
$\,T\hskip-3pt_L\w\hskip-1.8pt M\nh$, the tangent bundle $\,T\nh M\,$ 
of $\,M\,$ restricted to $\,L$, over the sub\-bun\-dle $\,T\hn L$. If
$\,L\,$ is totally geodesic relative to a tor\-sion-free connection
$\,\nabla\hs$ on $\,M\nh$, the sub\-bun\-dle $\,T\hn L\,$ is parallel
(invariant under parallel transports) for the connection in 
$\,T\hskip-3pt_L\w\hskip-1.8pt M\,$ induced by $\,\nabla\nh$, so that the
latter connection descends to one in $\,N\nh L$, called the {\it normal
connection\/} of $\,L$, and denoted here by $\,\nabla\nrm\nnh$. Note that,
$\,\nabla\hs$ being tor\-sion-free, a $\,\nabla\nh$-par\-al\-lel
distribution is necessarily in\-te\-gra\-ble, and its leaves are 
totally geodesic.
\begin{lemma}\label{flnrcl}Let\/ $\,L\,$ be a leaf of a\/
$\,\nabla\nh$-par\-al\-lel distribution $\,\vz\hs$ on a manifold\/ 
$\,M$ with a fixed tor\-sion-free connection\/ $\,\nabla\nh$. Then
the normal connection\/ $\,\nabla\nrm\nnh$ of\/ $\,L\,$ is flat and,
for any 
$\,\vz$-pro\-ject\-a\-ble local vector field $\,w\,$ in $\,M\nh$,
restricted to the intersection of its domain with $\,L$,
\begin{equation}\label{prl}
w\,\mathrm{\ projects\ onto\ a\ }\,\nabla\nrm\nh\hyp\mathrm{par\-al\-lel\
local\ section\ of\ }\,N\nh L.
\end{equation}
\end{lemma}
\begin{proof}For $\,w\,$ as above,
if a local vector field $\,v\,$ 
is tangent to $\,\vz\nh$, so must be both 
$\,\ns w\w\hn v\,$ and $\,\ns v\w\nh w$, the former as
$\,\vz\hs$ is $\,\nabla\nh$-par\-al\-lel, the latter due to
(\ref{prj}), and flatness of $\,\,\nabla\nrm$ follows due to the abundance of
$\,\nabla\nrm\nh$-par\-al\-lel sections of $\,N\nh L$.
\end{proof}
We recall two well-known facts about 
pro\-ject\-a\-bil\-i\-ty of connections along in\-te\-gra\-ble distributions, 
defined in the Introduction.
\begin{lemma}\label{prjcn}Whenever a tor\-sion-free connection\/ 
$\,\nabla\hs$ on a manifold\/ $\,M\,$ is pro\-ject\-a\-ble along an
in\-te\-gra\-ble distribution\/ $\,\vz\nh$, it gives rise to a 
tor\-sion-free connection\/ $\,\mathrm{D}\,$ on each local leaf space\/
$\,\varSigma\,$
with\/ {\rm(\ref{fbr})}, characterized by\/
$\,\mathrm{D}\nh_v\w\hn w=\ns v\w\nh w\,$ 
for\/ $\,\vz\nh$-pro\-ject\-a\-ble vector fields\/ $\,v,w\,$ on the
open set\/ $\,\,U\subseteq M\,$ appearing in\/ {\rm(\ref{fbr})}, where the
same symbols\/ $\,v,w\,$ denote their projections onto\/ $\,\varSigma$.
\end{lemma}
\begin{proof}This is \cite[Lemma 2.2]{derdzinski-masood}.
\end{proof}
\begin{lemma}\label{lccoo}In local coordinates\/
$\,x\hh^1\nh,\dots,x\hh^n\nh$, let the co\-di\-men\-sion\/ $\,d\,$ 
distribution\/ $\,\vz\hs$ be spanned by the last\/ $\,n-d\,$
coordinate vector fields. Then a tor\-sion-free connection\/ $\,\nabla\hs$
is\/ $\,\vz\nh$-pro\-ject\-a\-ble if and only if 
its component functions satisfy the relations\/
$\,\vg_{\hskip-2.6ptaj}^{\hs i}\nh
=\nh\vg_{\hskip-2.6ptab}^{\hs i}\nh
=\nh\partial\nnh_a\w\vg_{\hskip-2.6ptjk}^{\hs i}\nh=0\,$ for all\/ 
$\,i,j,k\in\{1,\dots,d\}\,$ and\/ $\,a,b\in\{d+1,\dots,n\}$.

In the case of\/ $\,\vz\nh$-pro\-ject\-a\-bil\-i\-ty of\/
$\,\nabla\nh$,
the projected tor\-sion-free connection\/ $\hs\mathrm{D}$ on a local leaf
space\/ $\,\varSigma\,$ with the coordinates\/ $\,x\hh^i$ for\/
$\,i=1,\dots,d$, cf.\ Lemma\/~{\rm\ref{prjcn}}, has the component
functions\/ $\,\vg_{\hskip-2.6ptjk}^{\hs i}$.
\end{lemma}
\begin{proof}See \cite[Lemma 2.3]{derdzinski-masood}.
\end{proof}
\begin{corollary}\label{gedsc}For\/
$\,\nabla\nnh,M\nh,\vz\nh,\mathrm{D},\varSigma\,$ and\/ $\,\pi\,$ as
Lemma\/~{\rm\ref{prjcn}} and\/ {\rm(\ref{fbr})}, the local\/ $\,\pi$-im\-ages
of\/ $\,\nabla\nnh$-ge\-o\-des\-ics in\/ $\,M\,$ are\/
$\,\mathrm{D}\hh$-ge\-o\-des\-ics in\/ $\,\varSigma$.
\end{corollary}
A tor\-sion-free connection $\,\nabla\hs$ with the curvature tensor
$\,R\,$ on a manifold $\,M\,$ is pro\-ject\-a\-ble along an in\-te\-gra\-ble 
distribution $\,\vz\hs$ if and only if
\begin{equation}\label{crc}
\begin{array}{l}
\vz\,\mathrm{\ is\ }\,\nabla\nh\hyp\mathrm{par\-al\-lel,\ while,\ 
for\ any\
vector\ fields\ }\,w,w'\nh\mathrm{,\nnh\ the\ vector}\hyp\\
\mathrm{bundle\hs\
morphism\hs\ }\,R\hh(\,\cdot\,,w)w'\nnh:T\nh M\to T\nh M\,\mathrm{\
leaves\hs\ }\,\vz\,\mathrm{\ invariant,}
\end{array}
\end{equation}
or, in other words, $\,\ns w\w\hn v\,$ and 
$\,R(v,w)w'$, for any vector fields $\,w,w'\nh$, are sections of
$\,\vz\hs$
whenever so is $\,v$. In fact, pro\-ject\-a\-bil\-i\-ty of $\,\nabla\hs$
along $\,\vz\hs$ implies that $\,\vz\hs$ is
$\,\nabla\nh$-par\-al\-lel \cite[Lemma 2.1(ii)]{derdzinski-masood}, and so
(\ref{crc}) is nothing else than \cite[formula (2.2)]{derdzinski-masood}.
\begin{remark}\label{sgvec}
For $\,\,U\nh,\pi,\varSigma\,$ chosen as in (\ref{fbr}), any
$\,y\in\varSigma$, and any section $\,w\,$ of the restriction of
$\,T\hn U\hs$ to $\,L=\pi^{-\nnh1}\nh(y)\,$ which projects via $\,\pi\,$
onto a single vector in $\,T\nnh_y\w\varSigma$, the image of $\,w\,$ under the
quo\-tient-bun\-dle projection
$\,T\hskip-3pt_L\w\hskip-1.8pt M\to N\nh L\,$ is
$\,\nabla\nrm\nnh$-par\-al\-lel.

In fact, writing $\,w\,$ as a linear combination of the restrictions to
$\,L\,$  of $\,\vz$-pro\-ject\-a\-ble 
vector fields on $\,\,U\,$ having the $\,\pi$-im\-ages that trivialize
$\,T\nh\varSigma$, we see that the coefficients must be constant due to the
above “single vector” assumption, and our claim follows from (\ref{prl}).
\end{remark}
\begin{remark}\label{hrlft}
By a {\it horizontal distribution\/} for a bundle 
projection $\,\pi:U\to\varSigma$
we mean any vector sub\-bun\-dle $\,\mathcal{H}$ of 
$\,TU\,$ such that $\,TU=\mathcal{H}\oplus\vz\,$ for 
the vertical distribution $\,\vz=\kerd\pi$. {\it Horizontal
lifts\/} of vectors tangent to $\,\varSigma\,$ are then defined in the usual
fashion. The curvature form $\,\varOmega\,$ of $\,\mathcal{H}\hn$,
sending sections $\,w,w'$ of $\,\mathcal{H}\hs$ to the projection of
$\,[w,w']\,$ onto the quotient bundle $\,TU\nnh/\mathcal{H}\hn$, 
may then obviously be treated as valued in the $\,\vz\nh$. 
\end{remark}

\section{The simplest examples of pro\-ject\-a\-ble connections}\label{ep} 
\setcounter{equation}{0}
In all examples 
discussed below, except those involving ECS manifolds and Lie-group
actions, pro\-ject\-a\-bil\-i\-ty trivially
follows from the curvature condition (\ref{crc}).

Any flat tor\-sion-free connection
is pro\-ject\-a\-ble along any parallel distribution. 
More generally, on a Car\-tes\-i\-an-prod\-uct manifold, the product of two
tor\-sion-free connections on the factor manifolds is pro\-ject\-a\-ble along
either factor distribution. The local version of the 
de Rham decomposition theorem now implies pro\-ject\-a\-bil\-i\-ty of 
the Le\-vi-Ci\-vi\-ta connections of Riem\-ann\-i\-an manifolds along 
parallel distributions.

In the case of the Le\-vi-Ci\-vi\-ta connection $\,\nabla\hs$ of a
pseu\-\hbox{do\hs-}Riem\-ann\-i\-an metric, 
the curvature condition in (\ref{crc}) reads $\,R(v,\cdot\,,\cdot\,v')=0\,$
for any local sections $\,v\,$ of $\,\vz\hs$ and $\,v'$ of
$\,\vz^\perp\nnh$, so that pro\-ject\-a\-bil\-i\-ty of
$\,\nabla\hs$ along $\,\vz\hs$ is equivalent -- as pointed
out in \cite[formula (3.1)]{derdzinski-masood} -- to its
pro\-ject\-a\-bil\-i\-ty along $\,\vz^\perp\nnh$.

Whenever a distribution $\,\vz\,$ on a pseu\-do\hs-Riem\-ann\-i\-an
manifold is spanned by parallel vector fields, the Le\-vi-Ci\-vi\-ta
connection is pro\-ject\-a\-ble along $\,\vz\nh$, as for any 
parallel vector field $\,v\,$ one obviously has 
$\,R(\,\cdot\,,\,\cdot\,)\hh v=0$, and hence (\ref{crc}).

ECS manifolds -- see, e.g., \cite{derdzinski-terek-rr} -- are the  
pseu\-do\hs-Riem\-ann\-i\-an manifolds of dimensions
$\,n\ge4\,$ which have a parallel Weyl tensor without being
con\-for\-mal\-ly flat or locally symmetric. They exist for every
$\,n\ge4$, as shown by Roter \cite[Corol\-lary~3]{roter}, who also proved
that their metrics are all indefinite \cite[Theorem~2]{derdzinski-roter-77}.
Compact examples are known \cite{derdzinski-roter-10},
\cite{derdzinski-terek-ne}, \cite{derdzinski-terek-cl} in all 
dimensions $\,n\ge5$. Every ECS manifold carries a distinguished null
parallel distribution $\,\mathcal{D}\hs$ of fibre dimension $\,d\in\{1,2\}$,
discovered by Ol\-szak \cite{olszak}, and on some such manifolds with
$\,d=2\,$ there is a further distinguished 
parallel distribution $\,\mathcal{L}\,$ of dimension $\,1$,
contained in $\,\mathcal{D}\hn$. The Le\-vi-Ci\-vi\-ta connection
of any ECS manifold is pro\-ject\-a\-ble along $\,\mathcal{D}\hn$, and
also along $\,\mathcal{L}\,$ when the latter exists 
\cite[Proposition B]{derdzinski-terek-rr}.

In the cotangent bundle of a manifold carrying a tor\-sion-free connection, the
Le\-vi-Ci\-vi\-ta connection of any Patterson-Walker Rie\-mann-ex\-ten\-sion
metric \cite[p.\,26]{patterson-walker} is pro\-ject\-a\-ble along the vertical distribution.
See \cite[p.\ 313]{afifi}, \cite[Theorem 5.2]{derdzinski-masood}.

When the leaves of an in\-te\-gra\-ble distribution $\,\vz\hs$ on a
manifold $\,M\,$ are the orbits of an action on $\,M\,$ by a connected Lie
group $\,G$, a $\,G$-in\-var\-i\-ant tor\-sion-free connection
$\,\nabla\hs$ on $\,M\,$ need not be pro\-ject\-a\-ble along
$\,\vz\nh$, as clearly illustrated by isometric 
actions on Riemannian manifolds, the orbits of which – with rare exceptions –
are not tangent to parallel distributions (or even totally geodesic). 
Pro\-ject\-a\-bil\-i\-ty of $\,\nabla\hs$
along $\,\vz\hs$ does, however, follow in this case, if one also assumes that $\,\vz\hs$ is $\,\nabla\hs$-parallel.
In fact, the classical Lie-de\-riv\-a\-tive 
equality $\,[\nh\Lie\hskip-.5pt_v\w\nnh\nh\nabla]\hn_w\w w'
=[\nabla\hskip-3pt_w\w A]\hs w'-R\hh(\hn v,w)\hh w'$, 
with $\,A=\nabla\nh v$, cf.\ \cite[formula (1.8) on p.\,337]{schouten},
for vector fields $\,v,w,w'$, applied to  
infinitesimal af\-fine transformations $\,v\,$ associated with the
action of $\,G$, and hence spanning $\,\vz\nh$, then yields the clause
following (\ref{crc}).

\section{Examples arising from fibrations}\label{ea} 
\setcounter{equation}{0}
Suppose that we are given a bundle projection $\,\pi:M\to\varSigma$, a
horizontal distribution $\,\mathcal{H}\,$ for $\,\pi\,$ with the curvature
form $\,\varOmega\,$ treated – see Remark~\ref{hrlft} – as valued in the
vertical distribution $\,\vz\nh=\mathrm{Ker}\,d\pi$, a tor\-sion-free
connection $\,\mathrm{D}\,$ on the base manifold $\,\varSigma$, and a family
of tor\-sion-free connections $\,\nabla^z$ on the fibres $\,M\nnh_z\w
=\pi^{-\nnh1}\nh(z)$, $\,z\in\varSigma$, depending smoothly on $\,z$.
\begin{theorem}\label{frfib}Under the above assumptions, there exists a unique
connection\/ $\,\nabla\hs$ on the total space\/ $\,M\,$ such that, for any
sections\/ $\,v,v'$ of\/ $\,\vz\hs$ and the\/
$\,\mathcal{H}$-hor\-i\-zon\-tal lifts\/ $\,w,w'$ of any vector fields\/
$\,u,u'$ on\/ $\,\varSigma$,
\[
\mathrm{a)}\hskip6pt\ns v\w v'\nh=\nabla^z_{\hskip-3ptv}v'\nh,
\hskip8.5pt\mathrm{b)}\hskip6pt\ns w\w v=[w,v],
\hskip8.5pt\mathrm{c)}\hskip6pt\ns v\w w=0,
\hskip8.5pt\mathrm{d)}\hskip6pt\ns w\w w'\nh
=w''\nnh+\hs\varOmega(w,w')/2,
\]
the left-hand side in\/ {\rm(a)}, and\/ $\,v,v'$ on the right-hand side,
being all restricted to each fibre\/ $\,M\nnh_z\w$, and\/ $\,w''$ denoting
the\/ $\,\mathcal{H}$-hor\-i\-zon\-tal lift of\/ $\,\mathrm{D}_u\w u'\nh$.
This unique\/ $\,\nabla\hs$ is torsion-free, pro\-ject\-a\-ble
along the vertical distribution\/ $\,\vz\nh$, and\/ 
$\,\mathrm{D}\,$ is the resulting projected connection, on the base\/ 
$\,\varSigma\,$ serving as a global leaf space for\/ $\,\vz\nh$.
\end{theorem}
\begin{proof}For $\,v,v'\nh,w\hn_i\w,w'_{\nnh i},u_i\w,u'_i$ analogous to
$\,v,v'\nh,w,w'\nh,u,u'$ appearing above, but defined just locally, any
functions $\,\phi^i\nh,\psi^i$, and any connection $\,\nabla\hs$
with the stated properties, the $\,\nabla\nnh$-co\-var\-i\-ant derivative of
$\,v'\nh+\psi^iw\hn_i\w$ along $\,v+\phi^iw\hn_i\w$ must equal an 
obvious {\it explicit expression}, proving that $\,\nabla\hs$ is unique if it
exists. Choosing $\,w\hn_i\w$ which form a local trivialization of
of $\,T\nh\varSigma$, we use this the explicit expression to define
$\,\nabla\hs$ locally, and then the above uniqueness conclusion shows
that two such locally defined connections must agree on the intersection
of their domains, which completes the proof.
\end{proof}

\section{The normal exponential mappings}\label{ne} 
\setcounter{equation}{0}
By a {\it geometric realization\/}
of the normal bundle $\,N\nh L=T\hskip-3pt_L\w\hskip-1.8pt M\nh/T\hn L\,$
of a sub\-man\-i\-fold $\,L\,$ of a manifold $\,M\,$ we mean
any vector sub\-bun\-dle $\,\mathcal{N}\hs$ of
$\,T\hskip-3pt_L\w\hskip-1.8pt M\,$ with
$\,T\hskip-3pt_L\w\hskip-1.8pt M\nh=T\hn L\oplus\mathcal{N}\nh$. If
$\,M\,$ is equipped with a 
connection $\,\nabla\nh$, 
the {\it normal exponential mapping\/} 
$\,\mathrm{Exp}:\mathcal{E}\to M\,$ associated with $\,\mathcal{N}\hs$ is
defined by 
$\,\mathrm{Exp}(y,v)=\hs\mathrm{exp}\hn_y\w\hs v$, where
$\,\mathrm{exp}\hn_y\w$ is the exponential mapping of $\,\nabla\hs$ at
$\,y$, and the domain $\,\mathcal{E}\hs$ of
$\,\mathrm{Exp}$, open in the total space 
$\,\mathcal{N}\hn$, consists of all $\,(y,v)\in\mathcal{N}\hs$ such that 
$\,\mathrm{exp}\hn_y\w\hs v\,$ exists.
\begin{theorem}\label{maith}
Given an in\-te\-gra\-ble distribution\/ $\,\vz\hs$ on a manifold\/
$\,M\nh$, a tor\-sion-free connection $\,\nabla\hs$ on $\,M\nh$, 
pro\-ject\-a\-ble along\/ $\,\vz\nh$, a leaf\/ $\,L\,$ of\/
$\,\vz\nh$, and any geometric realization\/
$\,\mathcal{N}\subseteq T\hskip-3pt_L\w\hskip-1.8pt M\,$ of the
normal bundle\/ $\,N\nh L=T\hskip-3pt_L\w\hskip-1.8pt M\nh/T\hn L$, let\/  
$\,\mathrm{Exp}:\mathcal{E}\to M\,$ be the resulting normal exponential
mapping. Then the\/ $\,\mathrm{Exp}$-im\-age of every leaf of the 
restriction to\/ $\,\mathcal{E}\hs$ of the horizontal distribution of
$\,\nabla\nrm$ is contained in a leaf of\/ $\vz\nh$.
\end{theorem}
\begin{proof}For any $\,(z,v)\in\mathcal{E}\nh$, with $\,z\in U\hs$ and
$\,\,U\nh,\pi,\varSigma\,$ chosen as in (\ref{fbr}), let $\,w$ 
be the $\,\mathcal{N}$-hor\-i\-zon\-tal lift of the vector
$\,d\pi\nnh_z\w v\in T\hskip-3pt_{\pi(z)}\w\nh\varSigma$, so that $\,w\,$
projects under $\,\pi$ 
onto $\,d\pi\nnh_z\w v\,$  and, according to Remark~\ref{sgvec}, $\,w\,$
is a $\,\nabla\nrm\nnh$-par\-al\-lel section of $\,\mathcal{N}\nh$.
As $\,(z,v)=(z,w\hn_z\w)\in\mathcal{E}\hs$ and $\,\mathcal{E}\hs$ is open in
the total space of $\, \mathcal{N}\nh$, for all $\,y\,$ from some 
connected neighborhood $\,\,U\hskip-3pt_z\w$ of $\,z\,$ in $\,L\,$ the pairs
$\,(y,w\hn_y\w)\,$ lie both in $\,\mathcal{E}\hs$ and in a 
single leaf of the restriction to $\,\mathcal{E}\hs$ of the horizontal
distribution of $\,\nabla\nrm\nnh$, where
\begin{equation}\label{syw}
\mathrm{such\ }\,(y,w\hn_y\w)\,\mathrm{\ form\ a\ relatively\ open\ subset\
of\ the\ leaf,}
\end{equation}
and we may set $\,x(t,y)=\hs\mathrm{exp}\hn_y\w\hs tw\hn_y\w$, where
$\,0\le t\le1$. Making $\,\,U\hskip-3pt_z\w$ smaller, we further
choose $\,t_0\w,\dots,t_r\w$ with $\,0=t_0\w<\ldots<t_r\w=1\,$ such that,
for each $\,i=1,\dots,r$, the set
$\,\{x(t,y):(t,y)\in[\hs t_{i-1}\w,t_i\w]\times\,U\hskip-3pt_z\w\}\,$ is
contained in some open set $\,\,U\hskip-2pt_i\w$, with 
$\,(U\nh,\pi,\varSigma)=(U\hskip-2pt_i\w,\pi_i\w,\varSigma_i\w)\,$ satisfying
(\ref{fbr}), and possibly depending on $\,i$. Induction on
$\,i=0,\dots,r\,$ now shows that, for all $\,y\in U\hskip-3pt_z\w$, the points
$\,x(t_i\w,y)\,$ and vectors $\,\dot x(t_i\w,y)$, where
$\,\dot x(t,y)=d\hs[x(t,y)]/dt$, are all sent by the projection $\,\pi_i\w$
and its differential $\,d\pi_i\w$ onto a single point in, or, respectively,
single vector tangent to, the corresponding base $\,\varSigma_i\w$,
`single' meaning independent of $\,y$. 
In fact, for $\,i=0\,$ this is just our choice of $\,w\,$ and of the points
$\,y\,$ lying near $\,z\,$ in $\,L$, and hence in a single fibre of the
projection $\,\pi$. Suppose now that our claim holds for some $\,i<r$. The
curves $\,[\hs t_i\w,t_{i+1}\w]\ni t \mapsto x(t,y)\,$ are 
$\,\nabla\nnh$-ge\-o\-des\-ics and,
by Corollary~\ref{gedsc}, they project under $\,\pi\,$ onto geodesics of the
projected connection on $\,\varSigma_i\w$. By the inductive hypothesis, the
latter geodesics all realize the same initial value and the same initial
velocity, and so they do not depend on $\,y$, which obviously 
yields our claim for $\,i+1$, establishing the inductive step. Setting
$\,i=r\,$ we now see that all $\,x(1,y)=\hs\mathrm{Exp}\hs(y,w\hn_y\w)\,$
lie in a single fibre of $\,\pi$, and hence in a single leaf of 
$\,\vz\nh$, which, due to (\ref{syw}), completes the proof.
\end{proof}
Theorem 10.1 in the paper \cite{derdzinski-terek-tc} is a special case of our 
Theorem~\ref{maith}, obtained by applying Theorem~\ref{maith} to a compact
leaf of $\,\vz\nh=\mathcal{D}^\perp\nnh$, where
$\,\mathcal{D}\,$ is the distribution on an ECS manifold, mentioned
in Section~\ref{ep}, and assumed here
to be of the fibre dimension $\,d=1$.

\section{Co\-di\-men\-sion one and compact leaves}\label{co} 
\setcounter{equation}{0}
Following \cite{derdzinski-cw} we say that a co\-di\-men\-sion-one
in\-te\-gra\-ble distribution $\,\vz\hs$ on a 
manifold $\,M\,$ has the {\it dichotomy property\/} when 
every compact leaf $\,L\,$ of $\,\vz\hs$ has a 
neighborhood $\,\,U\,$ in $\,M\,$ such that the leaves of $\,\vz\hs$
intersecting $\,\,U\nnh\smallsetminus\nh L$
\begin{equation}\label{dch}
\begin{array}{rl}
\mathrm{i)}&\mathrm{are\ either\ all\ noncompact,\ or}\\ 
\mathrm{ii)}&\mathrm{they\ are\ all\ compact,}
\end{array}
\end{equation}
and in the latter case some
$\,\vz\nh$-sat\-u\-rat\-ed neighborhood of $\,L\,$ in $\,M\,$ 
can be dif\-feo\-mor\-phic\-al\-ly identified with $\,\bbR\nh\times L\,$
so as to make $\,\vz\hs$ the $\,L\,$ factor distribution.
(By a neighborhood of a set we mean here, as usual, an open set containing it,
and call a set $\,\vz\nh$-sat\-u\-rat\-ed if it is a union of
leaves of $\,\vz\nh$.)

In the following theorem and corollary, trans\-ver\-sal
o\-ri\-ent\-abill\-i\-ty of a co\-di\-men\-sion-one distribution
$\,\vz\hs$ on manifold $\,M\,$ obviously amounts to triviality
of $\,T\nh M\nnh/\vz\nh$, and can always be realized by passing to a
two-fold covering of $\,M\nh$.
\begin{proposition}\label{trodc}
Let\/ $\,\vz\hs$ be a trans\-ver\-sal\-ly o\-ri\-ent\-able 
co\-di\-men\-sion-one in\-te\-gra\-ble distribution on a manifold\/ $\,M\,$
such that some tor\-sion-free connection\/ $\,\nabla\hs$ on\/ $\,M\,$ is
$\,\vz$-pro\-ject\-a\-ble. Then\/ $\,\vz\hs$ has the dichotomy property.

Furthermore, when a compact leaf\/ $\,L\,$ of\/ $\,\vz\hs$ and
a neighborhood\/ $\,\,U\,$ of\/ $\,L\,$ in\/ $\,M\,$ 
satisfy\/ {\rm(\ref{dch}-i)}, one can choose this\/ $\,\,U\,$ so that
\begin{equation}\label{fel}
\mathrm{\nh\ for\nh\ every\nh\ leaf\nh\ }\,L\nnh'\mathrm{\nh\ of\nh\
}\,\vz\hs\mathrm{\nh\ intersecting\nh\
}\,\,U\,\mathrm{\nh\ the\nh\ closure\nh\ of\
}\,L\nnh'\mathrm{\nh\ intersects\nh\ }\,L.
\end{equation}
\end{proposition}
\begin{proof}For a fixed compact leaf $\,L\,$ of $\,\vz\hs$ let us choose
$\,\mathcal{N}\hn,\mathcal{E}\hs$ and $\,\mathrm{Exp}\,$ 
as at the beginning of Section~\ref{ne}, with the obvious identification 
$\,\mathcal{N}\hn=N\nh L$. Every $\,a\in\bbR$ acts as the mapping of {\it
multiplication by\/} $\,a$, sending the total space 
$\,\mathcal{N}\hn=N\nh L$ into 
itself, and equal to $\,a\,$ times the identity on each fibre
$\,\mathcal{N}\nh_y\w=\tym\nh/\tyl$. Due to compactness of $\,L$, the
restriction of $\,\mathrm{Exp}\,$ to some neighborhood
$\,\,U'\subseteq\mathcal{E}\hs$ of the zero section
$\,L\,$ in $\,\mathcal{N}\hn$, closed under multiplications by all
$\,c\in[\hs0,1)$, maps $\,\,U'$ dif\-feo\-mor\-phi\-cal\-ly onto a
the neighborhood $\,\mathrm{Exp}\hh(U')\,$ of $\,L\,$ in $\,M\nh$. 
The normal bundle 
$\,N\nh L=T\hskip-3pt_L\w\hskip-1.8pt M\nh/T\hn L\,$ being 
trivial,
the holo\-nomy group $\,\varGamma\hs$ of the normal connection
$\,\nabla\nrm\nnh$ in $\,N\nh L\,$ is a multiplicative sub\-group of
$\,(0,\infty)$. If $\,\varGamma\nh=\{1\}$, the
case (\ref{dch}-ii) of the dichotomy property 
follows, as $\,\mathcal{N}\hs$ is trivialized by
$\,\nabla\nrm\nnh$-par\-al\-lel sections.

Otherwise, $\,\varGamma\hs$ contains some $\,q\in(0,1)$. It suffices to
show that, given $\,z\in L$,
\begin{equation}\label{tcs}
\mathrm{one \nh\ has\ (\ref{fel})\nh\ with\nh\ }\,\,U\,\mathrm{\nh\
replaced\nh\ by\ some\nh\ neighborhood\nh\ }\,\,\uz\mathrm{\nh\ of\nh\
}\,z\,\mathrm{\nh\ in\nh\ }\,M\nh,
\end{equation}
since (\ref{fel}) will then hold for the union $\,\,U\,$ of all such 
$\,\uz$, obviously
leading to the case (\ref{dch}-i) of the dichotomy property.

To this end, we fix $\,u\in\mathcal{N}\nh_y\w\smallsetminus\{0\}$,  
a piecewise $\,C^1$ loop $\,\lp:[a,b\hh]\to L\,$ at $\,z$
in $\,L\,$ with the $\,\nabla\nrm\nnh$-par\-al\-lel transport along 
$\,\lp\,$ in the line bundle $\,\mathcal{N}\hs$ equal to the multiplication by 
$\,q\,$ in the line $\,\mathcal{N}\nh_z\w$.

The union of the
$\,\nabla\nrm\nnh$-hor\-i\-zon\-tal lifts of $\,\lp\,$ with the initial
conditions ranging over $\,\{tu:t\in[\hs0,1]\}\,$ is a compact subset of
the total space $\,\mathcal{N}\hn$, being a continuous image of
$\,[\hs0,1]\times[a,b\hh]$, and so its image under the multiplication by some
sufficiently small $\,c\in(0,1)\,$ is contained in the neighborhood 
$\,\,U'\nnh\subseteq\mathcal{E}\nh$, chosen above, of the zero section 
$\,L$ in $\,\mathcal{N}\hn$. The
$\,\nabla\nrm\nnh$-hor\-i\-zon\-tal lifts of $\,\lp\,$ with the initial 
conditions in $\,\{tu:t\in[\hs0,c\hh]\}\,$ thus lie in $\,\,U'$ and, by
Theorem~\ref{maith}, each of their $\,\mathrm{Exp}$-im\-age curves is 
contained in a leaf of $\,\vz\nh$. Thus, if $\,|\hh t|\le c$, the points
$\,x(t)=\mathrm{exp}\hn_z\w\hs tu\,$ and $\,x(qt)$ lie 
in the same leaf of $\,\vz\nh$, so that the leaf contains
$\,x(q^k\hn t)\,$ for all integers $\,k>0$, and 
$\,x(q^k\hn t)\to z\in L\,$ as $\,k\to\infty$. As the
$\,\nabla\nnh$-ge\-o\-des\-ic $\,t\mapsto x(t)\,$ is transverse to the leaf 
$\,L\,$ at $\,z=x(0)$, it intersects -- due to the standard local form
of  in\-te\-gra\-ble distributions -- all leaves of $\,\vz\hs$ intersecting 
some neighborhood $\,\,\uz$ of $\,z\in M\nh$, and (\ref{tcs}) follows,
completing the proof.
\end{proof}
Applying Proposition~\ref{trodc} to $\,\vz\nh=\mathcal{D}^\perp\nnh$, where
$\,\mathcal{D}\,$ is the distribution on an ECS manifold, mentioned
in Section~\ref{ep} and assumed here
to be of dimension $\,d=1$, we obtain \cite[Theorem 10.2]{derdzinski-terek-tc}.

The following corollary is in turn a special case of 
\cite[Theorem 4.1]{derdzinski-terek-tc}, and arises here as
the immediate result of
combining \cite[Theorem 4.1]{derdzinski-terek-tc} with 
Proposition~\ref{trodc}.
\begin{corollary}\label{fibrt}
If\/ $\,\vz\hs$ is a trans\-ver\-sal\-ly o\-ri\-ent\-able 
co\-di\-men\-sion-one in\-te\-gra\-ble distribution on a compact manifold\/ 
$\,M\nh$, some tor\-sion-free connection\/ $\,\nabla\hs$ on\/ 
$\,M$ is $\,\vz$-pro\-ject\-a\-ble, and some compact leaf of\/
$\,\vz\hs$ 
realizes the sat\-u\-rat\-ed-neigh\-bor\-hood case\/ {\rm(\ref{dch}-ii)}
of the dichotomy property 
resulting from Theorem\/~{\rm\ref{trodc}}, then\/ $\,M\,$
is dif\-feo\-mor\-phic to a bundle over the 
circle with the leaves of\/ $\,\vz\hs$ serving as the fibres.
\end{corollary}

\end{document}